\documentclass[12pt,psamsfonts]{amsart}
\usepackage{amsthm}
\usepackage{amssymb}
\usepackage{amsmath}
\usepackage{graphicx}
\usepackage{amscd}
\usepackage{amsfonts}
\usepackage{amsbsy}
\usepackage[english]{babel}
\usepackage{xcolor}
\usepackage[margin=1in]{geometry}
\usepackage{booktabs}
\usepackage{xcolor}
\usepackage{longtable}

\usepackage{pgfplots}
\newcommand{\circled}[1]{%
  \tikz[baseline=(char.base)]{\node[shape=circle,draw,inner sep=1pt] (char) {#1};}%
}

 \usepackage{tikz}
\usepackage{booktabs}

\usepackage{epsfig}
\usepackage{amssymb}
\usepackage{hyperref}

\newtheorem{theorem}{Theorem}%[section]
\newtheorem{corollary}[theorem]{Corollary}

\newtheorem{proposition}[theorem]{Proposition}

\newtheorem{lemma}[theorem]{Lemma}

\newcommand{\Z}{\mathbb Z}
\newcommand{\Q}{\mathbb Q}

\newcommand{\PP}{\mathbb P}
\newcommand{\FF}{\mathbb F}

\newcommand{\aaa}{{\bf a}}
\newcommand{\bbb}{{\bf b}}
\newcommand{\ccc}{{\bf c}}
\newcommand{\ddd}{{\bf d}}

\author[E. J. Iona\c{s}cu]{Eugen J. Iona\c{s}cu}
\address{ %\noindent
Department of Mathematics, Columbus State University, Columbus, GA, USA}
\email{ionascu@columbustate.edu}

\author[V.F. Sirvent]{V\'{\i}ctor F. Sirvent}
\address{ %\noindent
Departamento de Matem\'aticas, Universidad Cat\'olica del Norte, Antofagasta, Chile}
\email{victor.sirvent@ucn.cl}

\title{Hybrid Fibonacci-Tribonacci sequence and its unranked primes}
\date{\today}


\begin{document}

\begin{abstract} 
We introduce an  integer valued sequence, built from the same initial starting point as the Fibonacci sequence, alternating one Fibonacci rule with two tribonacci rules. We obtain a sequence which has many similar properties to the Fibonacci sequence. In this paper we show that there are infinitely many primes that do not appear in the factorization of any of the terms of our sequence. 
We characterize these primes through a geometric/dynamic description: the orbit structure of a M\"obius map on the projective line over the field of integers mod $p$.
Using the Chebotarev density theorem, we obtain a positive lower bound for the density of these primes.

\vspace{0.4cm}
\begin{center}
\textbf{In memoriam: Florian Luca}
\end{center}
\end{abstract}

\maketitle
\section{Introduction}

Let $\{a_n\}_{n\geq 1}$ be the integer sequence defined as:
\begin{equation}\label{eqn:theone}
a_n:=\left\{\begin{array}{ll}
a_{n-1}+a_{n-2}; &\text{ if } n\equiv 0 \pmod 3,   \ \ (n\ge 3)\ \\  
a_{n-1}+a_{n-2}+a_{n-3};  &\text{ if } n\not\equiv 0 \pmod 3, \ \ \ (n\ge 4),
\end{array}\right.
\end{equation}
 and  initial values $a_1=a_2=1$.
We observe that this sequence is obtained by using a combination of the Fibonacci and tribonacci sequence rules; for this reason, we call this sequence the \emph{hybrid Fibonacci-tribonacci sequence}. %, or more precisely, a $(2,3)$-\emph{bonacci sequence}. 
One can combine the rules in different ways, as in G\"uday and \c{S}ahin~(\cite{GS}). Among the period-3 patterns of Fibonacci/tribonacci rules starting from 1, 1, the pattern Fibonacci-tribonacci-tribonacci (FTT) is the shortest one that is not degenerate; the others are Fibonacci or eventually geometric (for more details see Section~\ref{s:remarks}).
 One can study longer patterns as in 
(\cite{GS}) but we are only interested in this particular case.
Its first values are as follows:
\begin{multline*}
 1, 1, 2, 4, 7, 11, 22, 40, 62, 124, 226, 350, 700, 1276, 1976, 3952, 7204, 11156, 22312, 40672, \\ 62984, 125968, 229624, 355592, 711184, 1296400, 2007584, 4015168, 7319152, 11334320,\ldots 
\end{multline*}
This sequence is not listed in~\cite{OEIS} at the time of writing this article.
What is surprising right from the start is that, the branches of the sequence do not satisfy a third-order linear recurrence but a second-order one, a simple fact recorded in Proposition~\ref{prop:rr} (see Section~\ref{seqstructure}). 
 
 In Table~\ref{construction2} we illustrate how the sequence $\{a_n\}$ is built by
 applying one Fibonacci rule (F) followed by two tribonacci rules (T).
 Running backwards the same pattern, extends the sequence uniquely to all integer indices; we describe in detail this construction and its properties in Section~\ref{s:rc}. 
 
There are many interesting connections of this sequence with combinatorial  and dynamical systems 
 considerations, but we will mainly look at it from a number theory point of view.  We are interested in the primes that enter in the factorization of $a_n$.  It appears that the 
prime factorization of $a_n$ contains a few distinct primes and a big gap between the small and the big primes. For example we have
$$a_{150}=2^{24}\cdot  11 \cdot  73 \cdot  1091\cdot  22953006893\cdot 
 39370003470079  .$$

 In Figure~1 we have a histogram showing the number of distinct primes distribution for the first 200 terms in $\{a_n\}$.

\[
\underset{Figure \ 1}{\epsfig{file=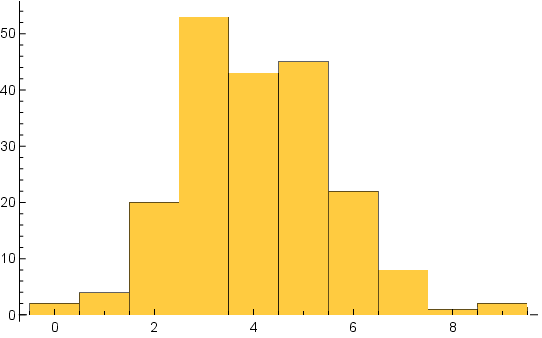,height=2in,width=2in}}\  
\]

In general, for a sequence of positive integers $\{x_n\}_{n\ge 1}$ and a natural number $m$, the {\it order of apparition} or {\it rank of appearance of} \(m\) in $\{x_n\}$ is  $$z(m)=\min\{k\ge 1:\ m \text{ divides } x_k\},$$
and let's say $m$ is {\it ranked} if this order of apparition is well defined and otherwise let's call it {\it unranked} (of course, these notions are relative to the given sequence $\{x_n\}_{n\ge 1}$ so to make that clear we will use the notation $z_X(m)$).

It is well known that every natural number is ranked for the Fibonacci sequence and also for the tribonacci sequence. The reason is simple. If the last coefficient of a linear recurrence with integer coefficients is a unit modulo $m$, then the recurrence can be run backwards modulo $m$, and the sequence is purely periodic modulo $m$ (\emph{cf.}~\cite{EPSW}). Hence, if the sequence extended to the negative indices contains the term $0$, then $0$ also appears modulo $m$ at some positive index, i.e., $m$ is ranked. The Fibonacci, tribonacci and Padovan sequences satisfy this condition, so every positive integer is ranked for each of them. The Lucas numbers and the Lagarias sequence~($x_0=3$, $x_1=1$, $x_{n+1}=x_{n}+x_{n-1}$, see \cite{lagarias1,lagarias2,Moree&Steven2001}) have no zero term, and they do have unranked primes.
Our hybrid sequence has no zero term either (its extension to the negative indices is given in~(\ref{eqn:negativec})), and we prove that it has infinitely many unranked primes.
 
The set of ranked primes for $\{a_n\}$ is denoted by $\mathcal R$. 
This set is clearly the set ${\mathcal P}\setminus {\mathcal U}$, where $\mathcal U$ is the set of unranked  primes for $\{a_n\}$ and ${\mathcal P}$ is the set of all primes.  
The first elements of  $\mathcal R$  are listed next:
$${\mathcal  R}=\{2,5,7,11,13,19,23, 29, 31, 37, 41, 43, 47, 53, 59, 61, 67, 73, 79, 83, 89, 97,\ldots \}.$$ 
We characterize the unranked primes in terms of the orbit structure of a M\"obius map defined over the projective line on $\FF_p=\Z/p\Z$ (Theorem~\ref{thm:dictionary}).

Our goal is to show that the set of unranked primes, i.e. $\mathcal U$, is infinite and give a lower bound for its density (in the set of prime numbers), this is done in Theorem~\ref{thm:main}.
To determine the exact density of this set is perhaps a quite difficult task since, let us just point out,  that in \cite{Moree&Steven2001}, the density of the ranked primes for the Lagarias sequence is shown to be 

\begin{equation}\label{eqn:MoreeSteven}
 \frac{1573727}{1569610}\underset{p\ prime}{\prod}(1-\frac{p}{p^3-1})\approx 0.577470679956
\end{equation}
%\comment{A decimal approximation of this constant?}
\noindent a result proved under the assumption that Generalized Riemann's  Hypothesis is true. 

%\comment{Explain the structure of the article }
The article is structured   as follows: In Section~\ref{seqstructure}, we study the structure of the sequence $\{a_n\}$ by introducing the  branches of the sequence  and computing its Binet formulae and generating function.
In Section~\ref{s:rc}, we  introduce the Lucas type companion sequences and the characterization of its ranked and unranked primes.
In Section~\ref{s:moebius}, we introduce a M\"obius map on the projective line of $\FF_p$, whose orbit structure helps to determine if a prime $p$ is ranked/unranked for the sequence $\{a_n\}$ (Theorem~\ref{thm:dictionary}).
In Section~\ref{s:results}, we prove the main result of the article: Theorem~\ref{thm:main}, which establishes a positive lower bound for the unranked primes and in particular, it shows that the set of unranked primes is infinite.
In Section~\ref{s:nu2} we determine the exact power of $2$ dividing each term $a_n$
(Theorem~\ref{lm:powers2a}).
In Section~\ref{s:remarks}, we list a series of remarks and open questions. Finally, the conclusions are presented in Section~\ref{s:conclusions}.
%%%%%%%%%%%%%%%%%%%%%%%%%%%%%%%%%%%%%%%%%%%%%%
\section{Sequence structure}\label{seqstructure}
%%%%%%%%%%%%%%%%%%%%%%%%%%%%%%%%%%%%%%%%%%%%%%%
%%%%%%%%%%%%%%%%%%%%%%%%%%%%%%%%%%%%%%%%%%%%%%%

We split the sequence $\{a_n\}$ modulo  3  into  three  different sequences: 
$\{b_{n}\}_{n\ge 1}$, $\{c_{n}\}_{n\ge 0}$ and $\{d_{n}\}_{n\ge 0}$, where
 $$b_n=a_{3n} , \quad  c_n=a_{3n+1},\quad  d_n=a_{3n+2}.$$

We call these sequences \emph{branches of} $\{a_n\}$.

\begin{proposition}\label{prop:rr}
The sequences $\{b_n\}_{n\geq 0}$, $\{c_n\}_{n\geq 0}$ and $\{d_n\}_{n\geq 0}$, satisfy the same recurrence relation,
\begin{equation}\label{eqn:rr}
x_n=6x_{n-1}-2x_{n-2},  \text{ for } n\geq 2;
\end{equation}
with initial values 
\begin{itemize}
\item  $b_0=\frac{1}{2}$, $b_1=2$, $b_2=11$, 
\item $c_0=1$, $c_1=4$,  
\item $d_0=1$,  $d_1=7$.  
\end{itemize}
\end{proposition}
 
\begin{proof}  In the next table we show the construction of $\{a_n\}$ in relation to the new sequences introduced.

\begin{table}[h]
\caption{Constructing the sequence $\{a_n\}$ and its branches} \label{construction2}
\centering
\renewcommand{\arraystretch}{1.4}
\begin{tabular}{l*{12}{c}}
\toprule
$n$      & 0 & 1 & 2 & 3 & 4 & 5 & 6 & 7 & 8 & 9 & 10 & 11 \\
rule     & \textcolor{red}{F} &\textcolor{red}{T}  & \textcolor{red}{T} &
           \textcolor{green!50!black}{F} & \textcolor{green!50!black}{T} & \textcolor{green!50!black}{T} &
           \textcolor{green!50!black}{F} & \textcolor{green!50!black}{T} & \textcolor{green!50!black}{T} &
           \textcolor{green!50!black}{F} & \textcolor{green!50!black}{T} & \textcolor{green!50!black}{T} \\
$a_n$    & $\tfrac{1}{2}$ &$1$ & $1$ & $2$ & $4$ & $7$ & $11$ & $22$ & $40$ & $62$ & $124$ & $226$ \\
new seq. & \circled{$b_0$} & $c_0$ & $d_0$ & \circled{$b_1$} & $c_1$ & $d_1$
         & \circled{$b_2$} & $c_2$ & $d_2$ & \circled{$b_3$} & $c_3$ & $d_3$ \\
\bottomrule
\end{tabular}
\end{table}
\noindent  We see how going backwards with the same pattern one can extend the sequence $\{b_n\}$ with $b_0=\frac{1}{2}$ so that  the recurrence (\ref{eqn:rr}) applies to all three sequences starting at $n=2$. So, following the definition of building $\{a_n\}$ and the table above, we have for all $n\ge 1$ 
$$
b_n=c_{n-1}+d_{n-1},\quad  c_n=b_n+c_{n-1}+d_{n-1}=2b_n,\quad d_n=c_n+b_n+d_{n-1}=3b_n+d_{n-1}.
$$

From here, we see that $$d_n=3b_n+d_{n-1}=3b_n+b_n-c_{n-1}=4b_n-2b_{n-1}\implies b_n=2b_{n-1}+d_{n-1} = $$
$$=2b_{n-1}+4b_{n-1}-2b_{n-2}. $$ Hence,  $b_n$  satisfies the linear recurrence  relation: $b_n=6b_{n-1}-2b_{n-2},$   for  $n\geq 3$. Because the initial values, $b_1=2$ and $b_2=11$, this recurrence forces $b_0=\frac{1}{2}$ if we want  it true for $n=2$.  Since $c_n=2b_n$, $c_n$ has the same recursion as $b_n$. Similarly, for $d_n$, we have 
$$6d_{n}-2d_{n-1}=6(4b_{n}-2b_{n-1})-2(4b_{n-1}-2b_{n-2})=24b_n-20b_{n-1}+4b_{n-2}\implies $$
$$6d_{n}-2d_{n-1}= 24b_n-20b_{n-1}+2(6b_{n-1}-b_n)=22b_n-8b_{n-1}=22b_n-4(6b_n-b_{n+1}) \implies$$
$$6d_{n}-2d_{n-1}=4b_{n+1}-2b_n=d_{n+1}.$$
\end{proof}

 Since the branches $\{b_n\}$, $\{c_n\}$ and $\{d_n\}$ of $\{a_n\}$ satisfy the linear recurrence relation~(\ref{eqn:rr}), they have Binet type formulae which follow from Theorem 2 of~\cite{GS}, once the roots of the characteristic polynomial are known. We briefly work this out next. The characteristic polynomial of the recurrence given in Proposition~\ref{prop:rr}
is $x^2-6x+2$, whose roots are $\alpha=3+\sqrt{7}$ and $\beta=3-\sqrt{7}$.
If we set $x_n=A\alpha^n+B\beta^n$, since the initial values of our sequences are known we can determine $A$ and $B$:

\begin{equation}\label{eq:defbcd}
\begin{array}{cl}
b_n=\dfrac{1}{4\sqrt{7}}\left[(\sqrt{7}+1)\alpha^n+(\sqrt{7}-1)\beta^n\right ],  & n\geq 1.\\
&\\
c_n=\dfrac{1}{2\sqrt{7}}\left[(\sqrt{7}+1)\alpha^n+(\sqrt{7}-1)\beta^n\right ],  & n\geq 0;\\
 & \\
d_n=\dfrac{1}{2\sqrt{7}}\left[(4+\sqrt{7})\alpha^n-(4-\sqrt{7})\beta^n\right ],  & n\geq 0;\\
 \end{array}
\end{equation}

Since $|\beta|<1$, it yields, for large values of $n$ the following asymptotic relations:
$$
b_n\approx\dfrac{7+\sqrt{7}}{28}\alpha^n,\quad
c_n\approx\dfrac{7+\sqrt{7}}{14}\alpha^n,\quad \text{and}\ \ 
d_n\approx\dfrac{7+4\sqrt{7}}{14}\alpha^n.
$$
This proves  the following proposition.
\begin{proposition}\label{prop:growth}
For $m$ sufficiently large, $m=3n+j$ with $j=0,1,2$, then
$$a_m\approx C_j \lambda^{m-j}, \ \ \text{where}\ \    \lambda=(3+\sqrt{7})^{1/3}\approx 1.7806309372823637662\ \ ,$$ 
$C_0=\frac{7+\sqrt{7}}{28}$, $C_1=\frac{7+\sqrt{7}}{14}$, and $C_2=\frac{7+4\sqrt{7}}{14}$.
\end{proposition}

The sequence $\{\frac{a_{n+1}}{a_n}\}_{n\ge 0}$ is well defined and it has three limit points: 
$$\frac{a_{3k+1}}{a_{3k}}=\frac{c_k}{b_k}=2,\ \frac{a_{3k+2}}{a_{3k+1}}=\frac{d_k}{c_k}\to \frac{1+\sqrt{7}}{2}\ \ \text{and} \ \frac{a_{3k+3}}{a_{3k+2}}=\frac{b_{k+1}}{d_k}\to \frac{2+\sqrt{7}}{3}.$$

\noindent
  The \emph{generating function of a sequence} ${\bf u}=\{u_n\}_{n\geq 0}$ is $F_{\bf u}(x):=\sum_{n \geq 0} u_n x^n.$

\begin{theorem}\label{thm: gf}
The generating function of $\aaa:=\{a_n\}_{n\geq 0}$ is
\begin{equation}\label{eqn:genfunc}
F_\aaa(x)=\dfrac{1 + 2 x + 2 x^2 - 2 x^3 - 4 x^4 + 2 x^5}{2(1-6x^3+2x^6)}, \ \ \  x\in (-\frac{1}{\lambda},\frac{1}{\lambda}).
\end{equation}
 
\end{theorem}
\begin{proof}
By  the definition of  the generating  function and the splitting of the sequence $a_n$ modulo 3, it yields
$$\begin{array}{rcl}
F_\aaa(x)&=&\sum_{n\geq 0} a_nx^n=
\sum_{n\geq 0} b_nx^{3n}+\sum_{n\geq 0} c_nx^{3n+1}+\sum_{n\geq 0} d_nx^{3n+2}\\ \\
&=&\sum_{n\geq 0} b_nx^{3n}+x\sum_{n\geq 0} c_nx^{3n}+x^2\sum_{n\geq 0} d_nx^{3n}\\ \\
&=& F_\bbb(x^3)+xF_\ccc(x^3)+x^2F_\ddd(x^3).   \label{eqn:F-splitting}
\end{array}$$
Using standard computations, we get
$$
 F_\bbb(y)=\dfrac{\frac{1}{2}-y}{1-6y+2y^2},\quad  F_\ccc(y)=2 F_\bbb(y)=\dfrac{1-2y}{1-6y+2y^2},\quad \ \text{and}\ \ F_\ddd(y)=\dfrac{1+y}{1-6y+2y^2}.
$$
Let us go through the details for the first of the above equalities. Because the series are absolutely convergent all the formal calculations can be justified within the interior of the interval of convergence: 
$$(1-6y+2y^2) F_\bbb(y)=\sum_{n\geq 0} b_ny^{n}-\sum_{n\geq 0} 6b_ny^{n+1}+\sum_{n\geq 0} 2b_ny^{n+2}=$$
$$b_0+b_1y+\sum_{n\geq 2} b_{n}y^{n}-(6b_0y+\sum_{n\geq 1} 6b_ny^{n+1})+\sum_{n\geq 0} 2b_ny^{n+2}=$$

$$\frac{1}{2}-y+\sum_{k\geq 0} b_{k+2}y^{k+2}-\sum_{k\geq 0} 6b_{k+1}y^{k+2}+\sum_{n\geq 0} 2b_ny^{n+2}=\frac{1}{2}-y\implies $$
$$F_\bbb(y)=\dfrac{\frac{1}{2}-y}{1-6y+2y^2}.$$
Similarly, we obtain the generating function $F_\ddd$.  After replacing  these expressions in the splitting for $F_\aaa(x)$,  we obtain the formula in (\ref{eqn:genfunc}).
\end{proof}

Expanding $F_\aaa$ at infinity gives

$$\sum_{n\ge 1} a_{-n}x^n=-F_\aaa\left(\frac{1}{x}\right)=\frac{2x-4x^2-2x^3+2x^4+2x^5+x^6}{2(6x^3-x^6-2)}=$$
$$-\frac{x}{2}+x^2+\frac{x^3}{2}-2 x^4+\frac{5 x^5}{2}+\frac{5 x^6}{4}-\frac{23 x^7}{4}+7 x^8+\frac{7 x^9}{2}-\frac{65 x^{10}}{4}+O\left(x^{11}\right)$$ 

\noindent which recovers the negative terms in (\ref{eqn:negativec}) [Section 3]. 
The sequence $\{c_n\}_{n}$ is listed in~\cite{OEIS} as A180034, and the similar sequence A154244, which satisfies the same recurrence but with different initial values, will play an important role in what follows. 
\par\vspace{0.1in}
\noindent

%%%%%%%%%%%%%%%%%%%%%%%%%%%%%%%%%%%%%%%%%%%%%%%%%%%%%%%%%%%
%%%%%%%%%%%%%%%%%%%%%%%%%%%%%%%%%%%%%%%%
\section{Ranked and unranked primes in the terms of $\{a_n\}$}\label{s:rc}
%%%%%%%%%%%%%%%%%%%%%%%%%%%%%%%%%%%%%
%%%%%%%%%%%%%%%%%%%%%%%%%%%%%%%%%%%%%%%%%%%

Let us consider the classical sequences $\{U_n\}$ and $\{V_n\}$ having the same recurrence as in (\ref{eqn:rr}) with the initial values $U_0=0$ and $U_1=1$,  $V_0=1$ and $V_1=3$. These are the sequences A154244 and A146963 in the OEIS.
  The Binet  formulae for our sequences $\{U_n\}$, $\{V_n\}$ are simply 
$$U_n=\frac{1}{2\sqrt{7}}(\alpha^n-\beta^n), \ \ \text{and}\ \  V_n=\frac{1}{2}(\alpha^n+\beta^n), n\ge 0,$$
and these expressions make sense for all integers $n$. 
The sequences $\{U_n\}$ and $\{2V_n\}$ are the standard 
Lucas type companion of the first and second kind with the recurence (\ref{eqn:rr})~(\emph{cf.}~\cite{Koshy}).

We observe that $V_n=3U_n-2U_{n-1}$, $b_n=\frac{U_n+V_n}{2}$ and $d_n=U_{n+1}+U_n=\frac{4V_{n+1}-5V_n}{7}$ by looking at the initial two values. This shows that our sequence can be written in terms of $U_n$ in the following way

\begin{equation}\label{eq:Un}
a_n=\begin{cases} b_k=2U_k-U_{k-1}=\frac{U_k+V_k}{2} \ \ \text{if}\ \ n=3k\ \ \\
c_k=4U_k-2U_{k-1}=U_k+V_k \ \ \text{if}\ \ n=3k+1\ \ \\
d_k=7U_k-2U_{k-1}=U_k+U_{k+1} \ \ \text{if}\ \ n=3k+2\ \ \\
\end{cases},
\end{equation} 
 for $k\ge 1$. We can actually use these relations and extend our sequence for negative indices.
 Running backwards the rules at $n=-2,-1,0$ are T,T,F, which give the linear system
 $$a_{-1}+a_0+a_1=1, \ \ a_{-2}+a_{-1}+a_0=1, \text{and} \ \ a_{-2}+a_{-1}=a_{0}. \ \ $$
Its unique solution is $a_{-2}=1$, $a_{-1}=-1/2$, $a_0=1/2$.
Equivalently, each branch satisfies: $x_{n-2}=(6x_{n-1}-x_n)/2$.
  The terms  for $n\in \{-18,\ldots,0\}$ are listed next:

\begin{equation}\label{eqn:negativec}
\left\{ \frac{1259}{16},\frac{1259}{8},-\frac{259}{2},\frac{223}{8},\frac{223}{4},-\frac{367}{8},\frac{79}{8},\frac{79}{4},-\frac{65}{4},\frac{7}{2},7,-\frac{23}{4},\frac{5}{4},\frac{5}{2},-2,\frac{1}{2},1,-\frac{1}{2},\frac{1}{2}\right\},
\end{equation}

These are rational numbers with denominators powers of $2$ and the prime numbers that divide the numerators are in the set $$\{2,5,7,13,23,37,79,223,367,1259,1777,5849,\ldots\}.$$
\noindent It may appear as surprising that most of the numerators in~(\ref{eqn:negativec}) are primes, but numeric computations show that about $4.4\ \%$ are primes. We will show that this set of primes is the same as for the forward sequence.

Because $\alpha\beta=2$, for $n\ge 1$,  we have $$U_{-n}=\frac{1}{2\sqrt{7}}\left(\alpha^{-n}-\beta^{-n}\right)=\frac{1}{2\sqrt{7}}\left(\frac{1}{\alpha^{n}}-\frac{1}{\beta^{n}}\right)=\frac{1}{2\sqrt{7}}\frac{\beta^{n}-\alpha^{n}}{\alpha^{n}\beta^{n}}=-\frac{U_n}{2^n}.$$ 
Similarly we get $V_{-n}=\frac{V_n}{2^{n}}$. 
As a result we have  for $k\ge 1$
\begin{equation}\label{eq:Unneg}
a_n=\begin{cases} \displaystyle \frac{U_{k+1}-4U_{k}}{2^{k+1}}=\frac{U_{k}-U_{k-1}}{2^{k}}, \ \ \text{if}\ \ n=-3k;\ \ \\ \\ 
 \displaystyle \frac{U_{k+1}-4U_{k}}{2^{k}}=\frac{U_{k}-U_{k-1}}{2^{k-1}},   \ \ \text{if}\ \ n=-3k+1;\ \ \\ \\ 
 \displaystyle \frac{U_{k+1}-7U_{k}}{2^{k}}=\frac{-(U_{k}+2U_{k-1})}{2^{k}},  \ \ \text{if}\ \ n=-3k+2.\ \ \\
\end{cases}
 \end{equation}

This shows that all the terms in the sequence $\{a_n\}$ are positive except the ones for which $n=-3k+2$ for $k\ge 1$.
Solving for $\alpha^n$ and $\beta^n$ in terms of $V_n$ and $U_n$ gives $\alpha^n=V_n+\sqrt{7}U_n$ and $\beta^n=V_n-\sqrt{7}U_n$. Then using again the equality $\alpha\beta=2$, we see that $V_n^2-7U_n^2=2^n$, which is very close to  Pell's equation. In fact, for $n$ even ($n=2k$), we have exactly the solutions of the Pell's Diophantine equation $x^2-7y^2=1$, if we let 
$x=\frac{V_{2k}}{2^k}$ and $y=\frac{U_{2k}}{2^k}$. We will show in Lemma~\ref{lm:powers2u} that $x$ and $y$ are integers.

As we mentioned in the Introduction, it is well known that every natural number is ranked for the Fibonacci sequence.  Actually for a prime $p\not=2,5$, we have a little more specific result (see \cite{Koshy}), to be precise

$$z_{\bf F}(p) \ \ \text{divides}\ \  \begin{cases} p-1 \ \ \ if \ \ \Bigl( \frac{5}{p} \Bigr) =1\\ \\ 
2(p+1) \ \ \ if \ \ \Bigl( \frac{5}{p}\Bigr) =-1
\end{cases}$$
\noindent for the Fibonacci sequence. Here we used the Legendre symbol $\Bigl( \frac{\ell }{p} \Bigr)$ defined, for $p\nmid \ell$, as $1$ if $\ell$ is a quadratic residue modulo $p$ and $-1$ if $\ell$ is not a quadratic residue modulo $p$~(\emph{cf.}~\cite[p. 68]{hardy-wright}).

Lucas~(\cite{lucas}) proved that for the sequence $\{U_n\}$ there is an analogous restriction on the ranked primes. 
In Section~\ref{s:moebius}, Corollary~\ref{coro:lucas}, we obtain it is  as a by-product of the dynamics of a M\"obius map.

 For a positive integer $m$, we denote by $\nu _p(m)$ the greatest integer $s$ such that the prime number $p$ to the power $s$ divides $m$. One simple observation here is that $\nu_3(a_n)=0$ for all $n$, or in other words $3$ is an unranked prime for our sequence. Indeed, from the recurrence of $U_n$ we get $U_k\equiv -2U_{k-2}\equiv U_{k-2}$ (mod 3).  So, from the initial values, we have $U_{2k}\equiv 0$ and $U_{2k+1}\equiv 1$ (mod 3). Then by (\ref{eq:Un})
$a_n\equiv \pm (U_k+U_{k-1})\equiv \pm 1$ (mod 3).

\begin{lemma}\label{lemma:activep}
 The set of ranked primes for $\{b_n\}$ is contained in the set of ranked primes of  $\{d_n\}$. As a result, the set of ranked primes of $\{a_n\}$ is the same as the set of ranked primes of $\{d_n\}$. 
\end{lemma}
\begin{proof}  Let us take a prime $p$ which divides $b_n$ for some $n\ge 1$. We know that for $n\ge 1$, we have 
$$b_n=\dfrac{7+\sqrt{7}}{28}\alpha^n+\dfrac{7-\sqrt{7}}{28}\beta^n, \ \   \text{and}\  d_n=\dfrac{7+4\sqrt{7}}{14}\alpha^n+\dfrac{7-4\sqrt{7}}{14}\beta^n.$$
These formulas can be written as 
$$b_n=\dfrac{\sqrt{7}+1}{4\sqrt{7}}\alpha^n+\dfrac{\sqrt{7}-1}{4\sqrt{7}}\beta^n, \ \   \text{and}\  d_n=\dfrac{\sqrt{7}+4}{2\sqrt{7}}\alpha^n-\dfrac{4-\sqrt{7}}{2\sqrt{7}}\beta^n.$$
Next we observe that $4\pm \sqrt{7}=(\sqrt{7}\pm 1)^2/2$. As a result, we have
$$d_{2n}=\frac{1}{4\sqrt{7}}[ ((\sqrt{7}+1)\alpha^n)^2-((\sqrt{7}-1)\beta^n)^2]=b_n[ (\sqrt{7}+1)\alpha^n-(\sqrt{7}-1)\beta^n]\implies $$
$$d_{2n}=b_n\cdot q_n,$$
\noindent where $q_n=(\sqrt{7}+1)\alpha^n-(\sqrt{7}-1)\beta^n$. 
Note that the sequences $\{q_n\}$ satisfies the recurrence ~(\ref{eqn:rr}) with $q_0=2$, $q_1=20$, thus the $q_n$ are integers.
 Therefore, $p$ divides $d_{2n}$ and we are done with the first statement in the lemma. The second statement in the lemma follows from the first part and the obvious observation that the set of ranked primes of $\{d_n\}$ is contained in the set of ranked primes of $\{a_n\}$. \end{proof}

\section{The M\"obius dynamics on $\PP^1(\FF_p)$}\label{s:moebius}

In this section we introduce a dynamical system based on a M\"obius map that   determines the ranked/unranked  dichotomy for the sequence $\{a_n\}$ in terms of the orbits of the map.

Consider the sequence $\{U_n\}$ satisfying the recurrence $U_{n+2}=6U_{n+1}-2U_n$ and initial values $U_0=0$, and $U_1=1$. 
Let $p$ be an odd prime, and consider $\FF_p=\Z/p\Z$ the field of integers mod $p$, and reduce the recurrence for $U_n$ 
mod $p$, for each $k\geq 1$, set the ratio 
$\rho_k:=[U_{k-1}:U_k]$ (using projective coordinates) in the projective line $\PP^1(\FF_p)=\FF_p\cup\{\infty\}$; 
it equal the ratio $U_{k-1}/U_k$ (in $\FF_p$) when $p$ does not divide $U_k$, and $\infty$ otherwise.
It is well-defined because two consecutive terms of $\{U_k\}$ are never both zero mod $p$: otherwise running the recurrence backwards  gives $U_m\equiv 0$, for all $m\leq k+1$, this is a contradiction since $U_1=1$.

We define the M\"obius transformation
$$
f: \PP^1(\FF_p)\to \PP^1(\FF_p), \quad  f(\rho):=\dfrac{1}{6-2\rho}.
$$
Since the determinant of the matrix associated to the M\"obius map is $2$, $f$ is a bijection on $\PP^1(\FF_p)$, if and only if  $p\neq 2$.

The map $f$ in projective coordinates is written as $f([x:y])=[y:6y-2x]$, so
 $\{\rho_k\}_{k\geq 1}$ is the orbit of $\rho_1=0$ under $f$, i.e.
$\rho_{k+1}=f(\rho_k)$. Indeed,
 obviously $\rho_1=0$, for $U_k\neq 0$, dividing the recurrence $U_{k+1}=6U_k -2U_{k-1}$, by $U_k$  yields
$U_{k+1}/U_k=6-2(U_{k-1}/U_k)$, so $\rho_{k+1}=U_k/U_{k+1}=1/(6-2\rho_k)=f(\rho_k)$.
Therefore, if $\rho_k=\infty$ then $f(\infty)=0=U_k/U_{k+1}$.

\begin{lemma}\label{lemma:orbit-0} Let $p$ be an odd prime. Then
$p$ is a ranked prime for the sequence $\{a_n\}$ if and only if  $7/2$ belongs to  the orbit of $0$ under the M\"obius map $f$.
\end{lemma} 
\begin{proof}
Since $d_k=7U_k-2U_{k-1}$, it vanishes mod $p$ if and only if $[U_{k-1}:U_k]=[7:2]$, i.e., $\rho_k\equiv7/2 \pmod p$.
If $p$ divides $U_k$ then $d_k=U_{k+1}\not\equiv 0$, so $\rho_k=\infty\neq 7/2$. 
Hence $p$ divides $d_k$ for some $k\ge 1$ if and only if $\rho_k=7/2$ for some $k\ge1$, i.e., if and only if $p$ is a ranked prime for $\{d_n\}$.
By Lemma~\ref{lemma:activep} the ranked prime sets of $\{a_n\}_n$ and $\{d_n\}_n$ coincide, so this proves the statement.
\end{proof}

\noindent
{\bf Examples:}
\begin{itemize}
\item $p=17$ is unranked: the orbit of $0$ under $f$ is %$\infty$ under $f$ is
 $f(0)=1/6=3$,  $f(3)=\infty$, and $f(\infty)=0$ so $(\rho_1,\rho_2,\rho_3)=(0,3,\infty)$.
Since $7/2\equiv 12$ is not in the $\{\rho_1,\rho_2,\rho_3\}$, 
hence the prime $17$ is unranked. Note that the length of the orbit is $3$, which is 
$t=z_{\bf U}(17)=3$ (Proposition~\ref{prop:conjugacy}).

\item $p=71$ is unranked: the orbit of $0$ under $f$ is:
$$(\rho_1,\ldots,\rho_{18})=(0,12,67,66,40,47,25,50,37,24,49,27,34,8,7,62,3,\infty).$$
Since $7/2\equiv 39 \pmod{71}$  is not in the orbit under $f$, it follows that $71$ is unranked. 
We remark that the length of the orbit is  $t=z_{\bf U}(71)=18$.
\item $p=13$ is ranked:
For $p=13$, $t=14$ and the orbit of $0$ under $f$ 
 contains $7/2$, indeed $\rho_{10}=10\equiv 7/2$, so $z_d(13)=10$.
 \item $p=23$ is ranked:
 Here $t=12$ and $\rho_9=15\equiv7/2$, so $z_d(23)=9$.
 The symmetry $\rho_{t-k}=3-\rho_k$ (which is described in detail in Proposition~\ref{prop:orbits}(c)) sends the position of
 $7/2$ to the position of $-1/2=3-7/2$. 
For $p=13$ it yields $\rho_4=-1/2$ and for $p=23$ it yields $\rho_3=-1/2$.
 Consequently $13\mid a_{-10}=-65/4$ and $23\mid a_{-7}=-23/4$, in agreement with
Corollary~\ref{coro:negative-n}.
\end{itemize}

Note that $\alpha/2$ and $\beta/2$ are the only fixed points of $f$. Indeed
the equation $f(\rho)=\rho$ implies that $2\rho^2-6\rho+1=0$, so
$\rho=(3\pm\sqrt{7})/2=\alpha/2,\beta/2$. If $p\neq2,7$ then the fixed points are different in $\PP^1(\FF_p)$.
Since $\alpha\beta=2$,  other expressions for the fixed points of the map $f$ are $1/\beta$ and $1/\alpha$, respectively.
Using the fixed points of $f$,
we can  define a M\"obius map, called the linearization of $f$, which is conjugate to $f$.
Let 
$$w(\rho)= \dfrac{\rho-(\alpha/2)}{\rho-(\beta/2)}, \quad w(\infty)=1;$$
for $\rho\in\FF_p$  and $p\neq 2,3,7$, note that $w(\rho)\in\FF_p(\sqrt{7})$, which is $\FF_{p}$ if $\left(\frac{7}{p}\right)=1$ and $\FF_{p^2}$ if $\left(\frac{7}{p}\right)=-1$.

We denote by  $\epsilon=\left(\frac{7}{p}\right) $, $G=\FF_p^{\times}$, the set of nonzero residues mod $p$, under multiplication  if $\epsilon=1$, and 
$G=N=\{z\in\FF_{p^2}\,:\, z^{p+1}=1\}$ if $\epsilon=-1$. Note that $G$ is cyclic of order $p-\epsilon$.

 \begin{proposition}\label{prop:conjugacy}
 The map $w$ is a bijection from $\PP^1(\FF_p)$ minus the fixed points of $f$ onto $G$ and $w(f(\rho))=\theta w(\rho)$, with $\theta=\alpha/\beta \in G$. %it conjugates $f$ to the multiplication by $\theta$.
Consequently:
\begin{enumerate}
\item[(a)] every non-fixed point has an orbit of length exactly $t=\text{ord }\theta=z_{\bf U}(p)$;
\item[(b)] the orbits are cosets of $H=\langle\theta\rangle$,
there are $j=(p-\epsilon)/t$ of them;
\item[(c)] the orbit of $\infty$ is  $H$;
\item[(d)] $H=G^j$, the unique subgroup of index $j$.
\end{enumerate} 
\end{proposition}
\begin{proof}
Let us first prove that $\theta$ is in $G$, indeed:
If $\left(\frac{7}{p}\right)=1$ then $\alpha,\beta\in\FF_p^{\times}$, since $\alpha\beta\neq 0$, thus $\theta\in\FF_p^{\times}$.
If $\left(\frac{7}{p}\right)=-1$, the Frobenius map $x\to x^p$ is the non-trivial automorphism of $\FF_{p^2}$ over $\FF_p$ and 
maps $\sqrt{7}$ to $-\sqrt{7}$. 
Thus $\alpha^p=\beta$, $\beta^p=\alpha$, it yields $\theta^{p+1}=1$ hence $\theta\in N$.

\smallskip

Since  $\alpha^2=6\alpha-2$, it follows
 $$f(\rho)-\alpha/2=\frac{2\alpha(\rho-\alpha/2)}{2(6-2\rho)},$$
 and similarly for $\beta$. After dividing both expressions, and setting $\theta=\alpha/\beta$, we proved $w(f(\rho))=\theta w(\rho)$.
 
 \smallskip

 If $\epsilon=1$ then $w$ is the M\"obius map on $\FF_p$ that send the fixed points $\alpha/2$, $\beta/2$ to $0$, $\infty$. Hence, it maps the remaining  points onto $\FF_p^{\times}$.
 If $\epsilon=-1$ Frobenius swaps $\alpha$, $\beta$ so $\overline{w(\rho)}=w(\rho)^p=1/w(\rho)$,  for $\rho\in\FF_p$, i.e, $w(\rho)\in N$.
  Since  $w$ is injective and 
 the cardinality of $\PP^1(\FF_p)$ and $N$ are equal to $p+1$, it follows that $w$ is onto $N$ .
 
  \smallskip

From $w(f(\rho))=\theta w(\rho)$ follows that $w(\rho_k)=\theta^k$, moreover  $w(\rho)=1$ only if $\rho=\infty$.
Hence $p$ divides $U_k$ if and only if $\rho_k=\infty$,
so $z_{\bf U}(p)=\text{ord }\theta=t$, and every non-fixed point its orbit length is exactly $t$. 
The orbits are cosets of $H$ the group generated by $\theta$ and there are $(p-\epsilon)/t$ cosets. Since $G$ is cyclic $H=G^j$.
  \end{proof}
 
 This proposition shows the apparently nonlinear dynamics of $f$ is conjugate to the map $w\to \theta w$ in $\FF_{p^2}$. 
 Its orbit structure is controlled by the cyclic group $G$, that means that all non-fixed point have the same orbit length $t$, the cycles are cosets of the group generated by $\theta$.
 We are interested that for a given prime, where inside $G$ the target $7/2$ lies relative to $\langle\theta\rangle$, which is answered in Theorem~\ref{thm:dictionary}.
 
 Proposition~\ref{prop:conjugacy} allows us to give a proof of the classical Lucas's result on unranked primes for Lucas sequences $\{U_n\}$:
 \begin{corollary}[Lucas]\label{coro:lucas}
 Let $p$ be a prime different from $2,3,7$. Then $p$ is ranked for $\{U_n\}$ and 
 $$
 z_{\bf U}(p) \ \ \text{divides}\ \  p-\Bigl( \frac{7}{p} \Bigr).
 $$
 \end{corollary}
 \begin{proof}
 Since $\theta\in G$, and the group $G$ is cyclic of order $p-\epsilon$ with $\epsilon=\left(\frac{7}{p}\right)$, and 
 $z_{\bf U}(p)$ is equal order $\theta$ by Proposition~\ref{prop:conjugacy}.
 By Lagrange's theorem it divides the cardinality of $G$.
 \end{proof}
 We would like remark that by direct computations we get $z_{\bf U}(2)=z_{\bf U}(3)=2$, since $U_2=6$ and $z_{\bf U}(7)=7$.

 \begin{theorem}\label{thm:dictionary}
 For $p\neq 2,3,7$, let $\mu:=w(7/2)$.
 For $k\geq 1$, $p$ is a divisor of $d_k$ if and only if $\theta^k=\mu$.
 Hence $p$ is ranked for $a_n$ if and only if $\mu$ belongs to $H=G^j$, i.e. $\mu$ is a $j$-th power in $G$, where $j=(p-\epsilon)/\text{ord }\theta$.
 If $p$ is a ranked prime then 
   $z_d(p)$ is the discrete logarithm of $\mu$ to base $\theta$ and $1\leq z_d(p)<t$.
 Equivalently, 
 $z_d(p)$ is the position of $7/2$ on the cycle of $\infty$; 
  $p$ is  unranked if and only if $7/2$ lies on one of the other $j-1$ cycles.
\end{theorem} 
\begin{proof}
$w(7/2)=\frac{7-\alpha}{7-\beta}=\frac{4-\sqrt{7}}{4+\sqrt{7}}=\mu$, observe that the denominators are nonzero since $\sqrt{7}\neq\pm4$ for $p\neq 3$.
By Proposition~\ref{prop:conjugacy} and the definition of $\rho_k$, follows $w(\rho_k)=\theta^k$, and $w$ is injective. Also $\mu\neq 1$ as $\sqrt{7}\not\equiv0$, so $k=t$ never works.
\end{proof}

\section{Main results}\label{s:results}
Let us consider the other branches of the sequence and negative indices.

Let $\sigma:=\frac{\sqrt{7}-1}{\sqrt{7}+1}=(4-\sqrt{7})/3$,
it belongs to $G$: if $\left(\frac{7}{p}\right)=1$ then $\sigma\in \FF_p^{\times}$, and if
$\left(\frac{7}{p}\right)=-1$ then $\sigma\in N$, since its norm is $\lVert \sigma\rVert=(16-7)/9=1$.

\begin{proposition}\label{prop:orbits}
Let $p$ be a prime different from $2,3,7$, $\sigma=\frac{\sqrt{7}-1}{\sqrt{7}+1}$ and 
$q_k=(\sqrt{7}+1)\alpha^k-(\sqrt{7}-1)\beta^k=20U_k-4U_{k-1}$.
\begin{enumerate}
\item[(a)] For $k\geq 1$, $b_k=2U_k-U_{k-1}$ vanishes mod $p$ if and only if  $\rho_k=2$ ($w=-\sigma$), $c_k=2b_k$ vanishes exactly when $b_k$ does, $q_k=20U_k-4U_{k-1}$ vanishes mod $p$ if and only if  $\rho_k=5$ ($w=\sigma$), and $d_k$ vanishes at $\rho_k=7/2$ ($w=\mu=\sigma^2)$.
Thus $p$ divides $b_k$ for some $k$, if and only if $-\sigma\in H$, similarly $p$ divides $q_k$ if and only if $\sigma\in H$. 
\item[(b)] Let $D(\rho):=\frac{2\rho^2-1}{2(2\rho-3)}$.
Then $w(D(\rho))=w(\rho)^2$, $\rho_{2k}=D(\rho_k)$ and $D^{-1}(7/2)=\{2,5\}$.
Consequently, $d_{2k}\equiv 0 \pmod p$ if and only if $b_kq_k\equiv 0\pmod p$. 
%In particular,  $R(b_n)\subset R(d_n)=R(a_n)$.
\item[(c)] Let $\iota(\rho)=3-\rho$, it satisfies $\iota\circ f\circ\iota=f^{-1}$, $w\circ\iota=1/w$, $\iota(\infty)=\infty$. Hence $\rho_{t-k}=3-\rho_k$, for $1\leq k< t$, and $\iota(7/2)=-1/2$, $\iota(2)=1$.
\end{enumerate}
\end{proposition}

Note that statement (b)  defines the duplication map $D$, a degree $2$ map, such that $\rho_{2k}=D(\rho_k)$. And statement 
(c) shows the internal symmetry of the maps $f$ and $w$.
We also add that (b) gives a geometric proof of Lemma~\ref{lemma:activep}.

\begin{proof}

Observe that the points $2,5,7/2$ are not fixed by the map $f$ for $p\neq 2,3,7$. 
Since 
$$
w(2)=\dfrac{4-\alpha}{4-\beta}=\dfrac{1-\sqrt{7}}{1+\sqrt{7}}=-\sigma, \quad 
w(5)=\dfrac{10-\alpha}{10-\beta}=\dfrac{7-\sqrt{7}}{7+\sqrt{7}}=\sigma,
$$
and by Theorem~\ref{thm:dictionary}  $w(7/2)=\mu$.
Since $w$ is injective and $w(\rho_k)=\theta^k$, the vanishing condition follows. This proves statement (a).

\smallskip

Using $\alpha^2/2=3\alpha-1$ it follows that
$D(\rho)-\alpha/2=(\rho-\alpha/2)^2/(2\rho-3)$, and similarly for $\beta$. 
Dividing both expressions, we get the desired expression for the map $D$.
Also $w^2=\mu=\sigma^2$ if and only if $w=\pm\sigma$ if and only if $\rho\in\{5,2\}$, by (a).
Proving in this way statement (b).

\smallskip

From $3-\alpha/2=\beta/2$ and $3-\beta/2=\alpha/2$, it follows
$$w(3-\rho)=\frac{\beta/2-\rho}{\alpha/2-\rho}=\frac{1}{w(\rho)}.$$
The rest follows from $H=H^{-1}$ and $w(\rho_{t-k})=\theta^{-k}$.
This completes the proof of  statement (c).
\end{proof}

\begin{corollary}\label{coro:negative-n}
For $p\neq 2,3,7$, $p$ divides the numerator of $a_n$ for $n<0$, if and only if $p$ is ranked. Moreover, if $z_d(p)=k$ then $p$ divides $a_{-3(t-k)+2}$ and this is the first such index of the third branch.
\end{corollary}
\begin{proof}
Let $k\ge 1$. By (\ref{eq:Unneg}), the numerators of $a_{-3k}$ and $a_{-3k+1}$ are, up to sign and powers of $2$, equal to $U_k-U_{k-1}$, and the numerator of $a_{-3k+2}$ is, up to sign and a power of $2$, equal to $U_k+2U_{k-1}$.
Two consecutive terms of $\{U_n\}$ are never both divisible by $p$, so if $p\mid U_k$ then neither $U_k-U_{k-1}$ nor $U_k+2U_{k-1}$ is divisible by $p$. Otherwise $\rho_k\in\FF_p$, and
$$
p\mid U_k-U_{k-1}\iff \rho_k=1,\qquad p\mid U_k+2U_{k-1}\iff \rho_k=-\tfrac12 .
$$
By Proposition~\ref{prop:orbits}(c) we have $w(-1/2)=w(\iota(7/2))=1/\mu$ and $w(1)=w(\iota(2))=-1/\sigma$. Since $w(\rho_k)=\theta^k$ and $w$ is injective, $p$ divides the numerator of $a_{-3k+2}$ if and only if $\theta^k=\mu^{-1}$, and $p$ divides the numerator of $a_{-3k}$ or $a_{-3k+1}$ if and only if $\theta^k=-\sigma^{-1}$.

Because $H=\langle\theta\rangle$ is a group, $\theta^k=\mu^{-1}$ for some $k\ge 1$ if and only if $\mu\in H$, i.e., if and only if $p$ is ranked (Theorem~\ref{thm:dictionary}). If $\theta^k=-\sigma^{-1}$ for some $k$, then $-\sigma\in H$, hence $\mu=\sigma^2=(-\sigma)^2\in H$ and $p$ is ranked. This proves the first statement.

If $z_d(p)=k$, then $\theta^k=\mu$ with $1\le k<t$, and the exponents $\ell\ge 1$ with $\theta^\ell=\mu^{-1}$ are exactly $\ell\equiv t-k \pmod t$. The smallest one is $\ell=t-k$, so $a_{-3(t-k)+2}$ is the first term of the third branch with negative index whose numerator is divisible by $p$.
\end{proof}

Let $p$ be a prime such that $\left(\frac{2}{p}\right)=\left(\frac{3}{p}\right)=1$, $\left(\frac{7}{p}\right)=-1$,
$p\equiv -1\pmod 4$. Equivalently, by quadratic reciprocity and the Chinese remainder theorem
$p\equiv 23$, $71$ or $95 \pmod{168}$.
Hence $7$ is not a square in $\FF_p$,
so $G=N$ is cyclic of order $p+1$, with $8$ a factor of $p+1$, since $p\equiv 7\pmod 8$.
Let $g$ be a generator of $N$ and $N^k$ denotes the subgroup of $k$-th powers.

\begin{lemma}\label{lemma:squares}
 $\theta$ is an element of $N^2$. More precisely, $\theta=\eta_0^2$, with $\eta_0=\alpha/y\in N$, where $y\in\FF_p$, $y^2=2$. Moreover $\sigma$ is not in $N^2$.
\end{lemma}
\begin{proof}
Notice that $y$ exists since $\left(\frac{2}{p}\right)=1$. 
So $\eta_0^{p+1}=\alpha^{p+1}/y^{p+1}=\alpha\beta/y^2=2/2=1$ and $\eta_0^2=\alpha^2/2=\theta$.

On the other hand, suppose that $\sigma=z^2$ with $z=c+d\sqrt{7}$ in $N$. Then $c^2+7d^2=4/3$, $2cd=-1/3$, and $c^2-7d^2=\lVert z\rVert=1$. Adding the first and third equalities yields
$c^2=7/6$, hence $\left(\frac{7/6}{p}\right)=\left(\frac{42}{p}\right)=1$.
But 
$$
\left(\frac{42}{p}\right)=\left(\frac{2}{p}\right)\left(\frac{3}{p}\right)\left(\frac{7}{p}\right)=-1.
$$ 
Hence $\sigma$ does not belong to $N^2$.
\end{proof}

The following theorem describes the $2$-adic valuation of $\text{ord }\theta$ for the ranked primes in these residue classes.
\begin{theorem}\label{thm:2-adic}
Let $p\equiv 23,\, 71,\, 95 \pmod{168}$. If $p$ is ranked then
$\nu_2(\text{ord }\theta)=\nu_2(p+1)-1$, or equivalently $\theta\in N^2\setminus N^4.$
In particular $4$ divides $\text{ord }\theta$, and if $\theta\in N^4$ then $p$ is unranked.
\end{theorem}
\begin{proof}
Write $H=\langle g^j\rangle$, with $j=(p+1)/t$. By Lemma~\ref{lemma:squares},
$H$ is a subgroup of $N^2$, hence $j$ is even, and $\sigma=g^u$ with $u$ odd.

If $p$ is ranked then $\mu=\sigma^2=g^{2u}$, so $\mu$ is in $H$ and $j$ divides $2u$.
Since $j$ is even and $u$ odd follows that $\nu_2(j)=1$, which is the first claim.
As $\nu_2(p+1)\geq 3$, it  follows $\nu_2(t)\geq 2$. 
If $\theta$ is an element of  $N^4$ then $H$ is a subgroup of $N^4$ and $4$ is a factor of $j$, so $p$ is unranked.
\end{proof}

\begin{proposition}\label{prop:N2}
Let $p\equiv 23,\, 71, 95\pmod {168}$. Then $\theta$ belongs to $N^4$ if and only if the polynomial $h(a)=8a^4-8a^2-7$ has a root in $\FF_p$.
\end{proposition}
\begin{proof}
Suppose that $\theta=\xi^4$, with $\xi$ in $N$. Then $(\xi^2/\eta_0)^2=1$, so $\xi^2=\pm\eta_0$.
Since $p\equiv3 \pmod 4$,  $-1=g^{(p+1)/2}\in N^2$, so $\eta_0=\zeta^2$, for some $\zeta=a+b\sqrt{7}\in N$, with $a,b\in\FF_p$.
Since $\eta_0=(3+\sqrt{7})/y$ it yields $a^2+7b^2=3/y$, $2ab=1/y$. 
Eliminating $b$ follows $a^4-\frac{3}{y}a^2+\frac{7}{4y^2}=0$, i.e. $(a^2-\frac{3}{2y})^2=\frac{1}{4}$, so $4a^2=3y\pm 2$.
The negative sign gives $a^2-7b^2=-1$, contradicting $\lVert \zeta\rVert=1$, hence $4a^2-2=3y$ and $(4a^2-2)^2=18$, i.e. $h(a)=0$.

On the other hand if $h(a)=0$ then $(4a^2-2)^2=18=9y^2$, so $4a^2-2=\pm 3y$.
Replacing $y$ by $-y$ if necessary (this only replaces $\eta_0$ by $-\eta_0$ and does not change $\theta=\eta_0^2$), we may assume $4a^2=3y+2$.
Here $a\neq 0$, else $p$ is a factor of $14$.
Let $b=1/(2ay)$ and $\zeta=a+b\sqrt{7}$. Then 
$7b^2=7/(2(3y+2))$, and a direct computation using $y^2=2$ yields 
$$
a^2+7b^2=\dfrac{3(3+y)}{3y+2}=\dfrac{3}{y} \quad\text{ and } \quad
a^2-7b^2=\dfrac{(3y+2)^2-14}{4(3y+2)}=1.
$$
So $\zeta\in N$ and $\zeta^2=(3+\sqrt{7})/y=\eta_0$, hence $\theta=\zeta^4\in N^4$.
\end{proof}

This is the main result of the article:

\begin{theorem}\label{thm:main}
Let $S'$ be the set of primes $p\equiv 23,71,95 \pmod{168}$ for which the polynomial $8a^4-8a^2-7$ has a root mod $p$.
Then the elements of $S'$ are unranked and $S'$ has natural density $1/32$. In particular the set of unranked primes is infinite.
\end{theorem}

Before giving the proof of the Theorem~\ref{thm:main}, we would like to give the idea of it.
 By Theorem~\ref{thm:dictionary}, a prime is unranked exactly when $\mu$ is not a power of $\theta$ in the cyclic group $N$ of order $p+1$.
 For $p\equiv 23, 71,95\pmod{168}$, $\theta$ is a square in $N$ but $\sigma=\sqrt{\mu}$ is not.
 If $p$ were ranked, then $\mu=\sigma^2$ would lie in the group generated by $\theta$, which is a subgroup of $N^2$.
 Counting the factors of $2$ in the cyclic group $N$, this
 forces $\nu_2(\text{ord }\theta)=\nu_2(p+1)-1$, i.e.,
 $\theta\in N^2\setminus N^4$ (Theorem~\ref{thm:2-adic}).
 Therefore, if $\theta\in N^4$, then $p$ is unranked. By Proposition~\ref{prop:N2}, $\theta\in N^4$ if and only if the polynomial $h(a)=8a^4-8a^2-7$ has a root mod $p$.
 Counting the primes with this property, this is done with
 the Chebotarev density theorem applied 
 to the splitting field of $h$, a field of degree $8$ over
 $\Q$ and to the cyclotomic field $\Q(\zeta_{168})$. The key point is that two fields intersect only in the biquadratic field 
 $\Q(\sqrt{2},\sqrt{-7})$.
 
\begin{proof}
The elements of $S'$ are unranked by Proposition~\ref{prop:N2} and Theorem~\ref{thm:2-adic}.
Now we proceed in 5 steps:

1.- (The splitting field:)
 The roots of $h(a)=8a^4-8a^2-7$ are $\pm\omega/2$ and $\pm\omega'/2$, where $\omega=\sqrt{2+3\sqrt{2}}$ and $\omega'=\sqrt{2-3\sqrt{2}}$. 
 Let $L=\Q(\omega,\omega')$ be the splitting field of $h$. Note $\sqrt{2}=(\omega^2-2)/3\in\Q(\omega)$.
%Let $F=\Q(\sqrt{2})$. 
The number $2+3\sqrt{2}$ has norm $-14$, which is not a square in $\Q$, so $2+3\sqrt{2}$ is not a square in $\Q(\sqrt{2})$, hence $[\Q(\omega):\Q]=4$ and the polynomial $h$ is irreducible.
Also $(\omega\omega')^2=-14$, so $\sqrt{-14}\in L$.
If $\omega'\in\Q(\omega)$ then $\sqrt{-14}\in\Q(\omega)$, so
$\Q(\omega)=\Q(\sqrt{2},\sqrt{-14})$, and $2+3\sqrt{2}$ would be a square in $\Q(\sqrt{2})$ or $-14$ times a square in $\Q(\sqrt{2})$; but their norms are $-14$ and $-1/14$, which are not squares in $\Q$.  So $\omega'$ is not in $\Q(\omega)$.
Hence $[L:\Q]=8$ and $\Q(\omega)$ is a subfield of $L$ that is not normal over $\Q$, thus $\text{Gal}(L/\Q)$ is not abelian.

2.- (The field $E$ and the element $z$): 
Let $E=\Q(\sqrt{2},\sqrt{-14})=\Q(\sqrt{2},\sqrt{-7})$.
It is contained in $L$ and $[E:\Q]=4$, so $[L:E]=2$.
An automorphisms of $L$ fixing $E$ maps $\omega\mapsto\pm \omega$ and $\omega'\mapsto\pm\omega'$, and fix $\omega\omega'=\pm\sqrt{-14}\in E$, so the two signs agree.
Therefore $\text{Gal}(L/E)=\{1,z\}$ and $z:(\omega,\omega')\mapsto (-\omega,-\omega')$.
Thus $1$ and $z$ act on the four roots of $h$ as follows: $1$ fixes all four roots and $z$ sends each root to its negative, it has no fixed points and is a product of two transpositions.

3.- (Independence from the congruence conditions:)
Let $\zeta_n$ be a primitive $n$-th root of unity and $\Q(\zeta_n)$ its corresponding cyclotomic field. 
Set $K=\Q(\zeta_{168})$ and $M=L\cap K$. 
Observe that $M$ is abelian over $\Q$, since a subfield of $K$.
Since $\sqrt{2}\in\Q(\zeta_8)$ and $\sqrt{-7}\in\Q(\zeta_7)$ it yields that $E\subseteq M$.
Since $[L:E]=2$, either $M=E$ or $M=L$. If $M=L$ then $L$ is abelian over $\Q$, which contradicts Step 1.
Hence $L\cap K=E$.

Let $\Gamma=\text{Gal}(LK/\Q)$, its order is
$$
|\Gamma|=\dfrac{[L:\Q][K:\Q]}{[E:\Q]}=\dfrac{8\cdot 48}{4}=96.
$$
And $\Gamma$ is identified by restriction to $L$ and to $K$, with the set of pairs $(\tau,c)\in\text{Gal}(L/\Q)\times\text{Gal}(K/\Q)$ that induces the same automorphism of $E$.

4.- (Frobenius and the factorization of $h$:) 
For a prime $p$ unramified in $LK$ (this excludes only finitely many primes, which do not affect densities),
the Frobenius element at $p$ is a pair $(\tau,c)$, where $c=p\pmod{168}$ and $\tau\in\text{Gal}(L/\Q)$ is, up to
conjugacy, the automorphisms acting as $x\mapsto x^p$ modulo a prime above $p$. 
The factorization of $h$ mod $p$ is read off from the cycles of $\tau$ on the roots.

For $p\equiv 23,71,95\pmod{168}$ follows  
$\left(\frac{2}{p}\right)=1$ and $\left(\frac{-7}{p}\right)=\left(\frac{-1}{p}\right)\left(\frac{7}{p}\right)=1$.
Hence $p$ splits completely in $E$, so $\tau$ restricted to $E$ is trivial, i.e., $\tau\in\{1,z\}$.
If $\tau=1$ then the polynomial $h$ factors into four linear factors mod $p$.
And if $\tau=z$ then $h$ is a product of two irreducible quadratics mod $p$.
So for these $p$, the polynomial $h$ has a root mod $p$ if and only if $\tau=1$.

5.- (Counting:) The set $S'$ consists of the primes whose Frobenius element is one of the three pairs $(1,c)$ with $c\in\{23,71,95\}$.
Each pair belongs to $\Gamma$, since $1$ and $c$ act trivially on $E$.
Conjugating by $(\tau',c')$ leaves $(1,c)$ unchanged, i.e. each of the previous pairs is central in $\Gamma$, thus each pair is its own conjugacy class.
By the Chebotarev density theorem~(\cite[VIII Theorem 10]{lang}) (stated below) each class has density $1/|\Gamma|$.
Hence $S'$ has density $3/96=1/32$.
\end{proof}

We would like to remark that $\text{Gal}(L/\Q)$ has order $8$ and acts of the four roots of the polynomial $h$, so it is Sylow 2-subgroup of $S_4$, that is the dihedral group $D_4$ of symmetries of a square, and its center is $\{1,z\}$.

Here we recall the statement of the Chebotarev density theorem:
\begin{theorem}[Chebotarev~\cite{lang}]
Let $M/\Q$ be a finite Galois extension with group $\Gamma$, and let $C\subseteq\Gamma$ be a union of conjugacy classes.
For a prime $p$ unramified in $M$ let $\text{Frob}_p\subseteq \Gamma$ denote its Frobenius conjugacy class. Then the set of prime $p$ with $\text{Frob}_p\subseteq C$ has a natural density $|C|/|\Gamma|$.
\end{theorem}

The set $S'$ begins with
$$
\left\{ 71, 239, 263, 431, 599, 911, 1031,  1103, 1367, 1439, 1607, 1871, 2087, 2207,\ldots
\right\}
$$

The elements of $S'$ are contained in the list of unranked primes for $\{a_n\}$, listed in Table~\ref{table:unranked}.
Neither the sequence $S'$ nor ${\mathcal U}$ is listed in~\cite{OEIS}, at the time of writing this article.

\begin{table}[h!]
\centering
\caption{Unranked primes ${\mathcal U}$ for the sequence $\{a_n\}$}\label{table:unranked}
\begin{tabular}{rrrrrrrrrr}
\hline
3 & 17 & 71 & 101 & 107 & 127 & 131 & 139 & 179 & 193 \\
197 & 239 & 263 & 271 & 283 & 293 & 349 & 359 & 419 & 431 \\
439 & 449 & 457 & 509 & 569 & 599 & 607 & 617 & 673 & 701 \\
727 & 757 & 761 & 787 & 797 & 809 & 823 & 859 & 877 & 911 \\
929 & 977 & 1019 & 1031 & 1049 & 1103 & 1117 & 1123 & 1213 & 1231 \\
1277 & 1279 & 1289 & 1291 & 1367 & 1373 & 1381 & 1399 & 1409 & 1439 \\
1499 & 1531 & 1597 & 1601 & 1607 & 1609 & 1619 & 1637 & 1663 & 1721 \\
1759 & 1789 & 1831 & 1861 & 1871 & 1873 & 1913 & 1951 & 1979 & 1999 \\
2017 & 2081 & 2087 & 2089 & 2113 & 2129 &  2131&  2153 & 2207 & 2269\\
\hline
\end{tabular}
\end{table}
 \noindent  For the unranked numbers for $\{a_n\}$, we have $\nu _p(a_n)=0$ for all $n$. These are unranked primes to our sequence, the precise ones in the first 337 primes which amount to about  $26.71\%$ of the total number of primes. Pushing the calculations all the way to the first 100,000 primes,  the results can be checked against the next table. 

\begin{table}[h]
\centering
\begin{tabular}{l*{8}{c}}
\toprule
$N$ (primes)     & 337   & 1{,}000 & 3{,}000 & 5{,}000 & 10{,}000 & 20{,}000 & 30{,}000 & 100{,}000 \\
unranked count   & 90    & 256     & 763     & 1{,}256 & 2{,}528  & 5{,}130  & 7{,}741  & 25{,}564 \\
density          & 26.71\% & 25.60\% & 25.43\% & 25.12\% & 25.28\% & 25.65\% & 25.80\% & 25.56\% \\
\bottomrule
\end{tabular}
\caption{Density of unranked primes for $\{a_n\}$ as $N$ (number of primes checked) increases.}
\label{tab:unranked-density}
\end{table}

The empirical density of $S'$ among the primes below $6\times 10^4$ is $3.07\%$, against the theoretical value of $1/32=3.125\%$.
Observe that the prime $359\equiv 23\pmod {168}$ is unranked but does not belong to $S'$, so $S'$ is a proper subset of  ${\mathcal U}\cap\{p\equiv 23,71,95\}$.
The smallest element of $S'$ is $p=71$: $t=18$, $p+1=72$, so $j=4$ and $\theta\in N^4$.

\begin{table}[h]
\centering\footnotesize
\setlength{\tabcolsep}{4pt}
\begin{tabular}{rrrrr@{\hspace{1.5em}}rrrrr}
\toprule
$p$ & $p \bmod 168$ & $t$ & $j$ & $\nu_2(j)$ & $p$ & $p \bmod 168$ & $t$ & $j$ & $\nu_2(j)$\\
\midrule
71 & 71 & 18 & 4 & 2 & 5303 & 95 & 102 & 52 & 2\\
239 & 71 & 10 & 24 & 3 & 5399 & 23 & 225 & 24 & 3\\
263 & 95 & 33 & 8 & 3 & 6143 & 95 & 512 & 12 & 2\\
431 & 95 & 108 & 4 & 2 & 6791 & 71 & 566 & 12 & 2\\
599 & 95 & 75 & 8 & 3 & 6911 & 23 & 1728 & 4 & 2\\
911 & 71 & 38 & 24 & 3 & 6983 & 95 & 873 & 8 & 3\\
1031 & 23 & 43 & 24 & 3 & 7247 & 23 & 1812 & 4 & 2\\
1103 & 95 & 276 & 4 & 2 & 7487 & 95 & 936 & 8 & 3\\
1367 & 23 & 171 & 8 & 3 & 7583 & 23 & 1896 & 4 & 2\\
1439 & 95 & 360 & 4 & 2 & 7919 & 23 & 66 & 120 & 3\\
1607 & 95 & 134 & 12 & 2 & 8087 & 23 & 674 & 12 & 2\\
1871 & 23 & 468 & 4 & 2 & 8423 & 23 & 1053 & 8 & 3\\
2087 & 71 & 522 & 4 & 2 & 8831 & 95 & 2208 & 4 & 2\\
2207 & 23 & 184 & 12 & 2 & 9767 & 23 & 814 & 12 & 2\\
2447 & 95 & 102 & 24 & 3 & 9839 & 95 & 492 & 20 & 2\\
2591 & 71 & 108 & 24 & 3 & 10103 & 23 & 1263 & 8 & 3\\
3623 & 95 & 906 & 4 & 2 & 10271 & 23 & 642 & 16 & 4\\
3767 & 71 & 314 & 12 & 2 & 10607 & 23 & 884 & 12 & 2\\
4127 & 95 & 516 & 8 & 3 & 11159 & 71 & 558 & 20 & 2\\
4271 & 71 & 1068 & 4 & 2 & 11447 & 23 & 954 & 12 & 2\\
4943 & 71 & 412 & 12 & 2 & 11831 & 71 & 2958 & 4 & 2\\
5279 & 71 & 1320 & 4 & 2 &  &  &  &  & \\
\bottomrule
\end{tabular}
\caption{The $43$ primes $p\equiv23,71,95\pmod{168}$ below $12000$ for which $8a^4-8a^2-7$ has a root mod $p$ (the set $S'$ of Theorem~\ref{thm:main}). Here $t=\text{ord }\theta=z_U(p)$, $j=(p+1)/t$. All satisfy $4\mid j$ (equivalently $\theta\in N^4$, by the proof of Theorem~\ref{thm:2-adic}), hence all are unranked. }%There are $1438$ primes below $12000$, and $1438/32\approx45$.}
\label{tab:S}
\end{table}

%%%%%%%%%%%%%%%%%%%%%%%%%%%%%%%%%%%%%%%%%%%%%%

\section{Other number theoretic results about $\{a_n\}$}\label{s:nu2}
%\comment{Do we need this section?}
It is clear that $2$ is a ranked prime for $\{a_n\}$ but we want to compute $\nu_2(a_n)$. 

\begin{lemma}\label{lm:powers2u}
For $n\in \mathbb N$, we have
\begin{equation}\label{eq:powers2u}
\nu_2(U_n)=\begin{cases} \lfloor \frac{n}{2} \rfloor   & \text{if}\ \ n\equiv 1, 2 \ \text{or}\ 3 \pmod 4, \\[1ex]
 \lfloor \frac{n}{2}  \rfloor+\nu_2(n)+2  & \text{if}\ \ n\equiv 0 \pmod 4.   \end{cases}
\end{equation}
\end{lemma}

\begin{proof}
Since $\alpha^2=16+6\sqrt{7}=2(8+3\sqrt{7})$ and $\beta^2=2(8-3\sqrt{7})$, we define the integers $X_m$, $Y_m$ by
$$
X_m+Y_m\sqrt{7}=(8+3\sqrt{7})^m,\qquad m\ge 0,
$$
so that $\alpha^{2m}=2^m(X_m+Y_m\sqrt{7})$ and $\beta^{2m}=2^m(X_m-Y_m\sqrt{7})$.
We have $X_0=1$, $Y_0=0$, and
$$
X_{m+1}=8X_m+21Y_m,\qquad Y_{m+1}=3X_m+8Y_m .
$$
Reducing modulo $2$ gives $X_{m+1}\equiv Y_m$ and $Y_{m+1}\equiv X_m \pmod 2$. Hence
$(X_m,Y_m)\equiv(1,0)\pmod 2$ for $m$ even and $(X_m,Y_m)\equiv(0,1)\pmod 2$ for $m$ odd.
In particular, $X_m+Y_m$ is odd for every $m\ge 0$.

\smallskip
\noindent\emph{Case $n=2m+1$ odd.} Using $\alpha=3+\sqrt7$ and $\beta=3-\sqrt7$,
$$
U_{2m+1}=\frac{2^m}{2\sqrt{7}}\Bigl[(3+\sqrt{7})(X_m+Y_m\sqrt{7})-(3-\sqrt{7})(X_m-Y_m\sqrt{7})\Bigr]
=2^m\,(X_m+3Y_m).
$$
Since $X_m+3Y_m\equiv X_m+Y_m\equiv 1 \pmod 2$, we get $\nu_2(U_{2m+1})=m=\lfloor n/2\rfloor$.

\smallskip
\noindent\emph{Case $n=2m$ even.} Here
$$
U_{2m}=\frac{\alpha^{2m}-\beta^{2m}}{2\sqrt{7}}=\frac{2^m\cdot 2Y_m\sqrt{7}}{2\sqrt{7}}=2^m\,Y_m,
\qquad\text{so}\qquad \nu_2(U_{2m})=m+\nu_2(Y_m).
$$
If $m$ is odd, i.e.\ $n\equiv 2\pmod 4$, then $Y_m$ is odd and $\nu_2(U_n)=m=\lfloor n/2\rfloor$.

Now let $m\ge 2$ be even, i.e.\ $n\equiv 0 \pmod 4$. Expanding $(8+3\sqrt{7})^m$ with the binomial theorem and writing $r=m-j$ for the exponent of $8$,
$$
Y_m=\sum_{\substack{1\le r\le m-1\\ r \ \text{odd}}} T_r,\qquad
T_r=\binom{m}{r}\,8^{\,r}\,3^{\,m-r}\,7^{(m-r-1)/2}.
$$
For $r=1$ we have $T_1=m\cdot 8\cdot 3^{m-1}7^{(m-2)/2}$, so $\nu_2(T_1)=\nu_2(m)+3$.
For odd $r\ge 3$, the identity $r\binom{m}{r}=m\binom{m-1}{r-1}$ and the fact that $r$ is odd give
$\nu_2\bigl(\binom{m}{r}\bigr)\ge \nu_2(m)$. Therefore
$$
\nu_2(T_r)\ \ge\ \nu_2(m)+3r\ \ge\ \nu_2(m)+9\ >\ \nu_2(T_1).
$$
It follows that $\nu_2(Y_m)=\nu_2(m)+3$. Since $\nu_2(m)=\nu_2(n)-1$, we conclude
$$
\nu_2(U_n)=m+\nu_2(m)+3=\Bigl\lfloor \frac{n}{2}\Bigr\rfloor+\nu_2(n)+2 .
$$
\end{proof}

\noindent
In particular, $U_{2m}=2^mY_m$, so $y=U_{2m}/2^m=Y_m$ is an integer. Similarly, $V_{2m}=2^mX_m$, so $x=V_{2m}/2^m=X_m$ is an integer, and $x^2-7y^2=1$.

For the sequence $\{a_n\}$ we have the following theorem.

\begin{theorem}\label{lm:powers2a}
For $n\in \mathbb N$, we have
\begin{equation}\label{eq:powers2a}\nu _2(a_n)=\begin{cases} \lfloor \frac{n}{6} \rfloor   & \text{if}\ \ n\equiv 1, 2 , 5, 7, 9 \ \text{or}\ 11 \pmod{12}, \\[1ex]
 \lfloor \frac{n}{6}  \rfloor+ 1 & \text{if}\ \ n\equiv 3  \ \text{or}\  10 \pmod{12},\\[1ex]
 \lfloor \frac{n}{6}  \rfloor+ 2 & \text{if}\ \ n\equiv 4  \ \text{or} \  8 \pmod{12},\\[1ex]
 \lfloor \frac{n}{6}  \rfloor-1  & \text{if}\ \ n\equiv 0 \pmod 6.
 \end{cases}
\end{equation}
\end{theorem}
\begin{proof}
We use the notation $X_m$, $Y_m$ from the proof of Lemma~\ref{lm:powers2u}, so that
$U_{2m}=2^mY_m$ and $U_{2m+1}=2^m(X_m+3Y_m)$. We need one more fact about these integers:
\begin{equation}\label{eq:XYmod8}
X_m\equiv 0 \pmod 8 \ \text{ and }\ Y_m \ \text{is odd, for every odd } m.
\end{equation}
Indeed, modulo $8$ the recurrences give $X_{m+1}\equiv 5Y_m$ and $Y_{m+1}\equiv 3X_m$, hence
$X_{m+2}\equiv 15X_m\equiv -X_m$ and $Y_{m+2}\equiv -Y_m \pmod 8$. Since $X_1=8$ and $Y_1=3$, (\ref{eq:XYmod8}) follows.

The cases $n=1,2$ are checked directly: $a_1=a_2=1$. For $n\ge 3$ write $n=3k+i$ with $i\in\{0,1,2\}$, and recall from (\ref{eq:Un}) that
$$
a_{3k}=b_k=2U_k-U_{k-1},\qquad a_{3k+1}=c_k=2b_k,\qquad a_{3k+2}=d_k=U_k+U_{k+1}.
$$
In all three cases $\lfloor n/6\rfloor=\lfloor k/2\rfloor$.

\smallskip
\noindent\emph{The branch $b_k$, $k\ge 1$.}
If $k=2m$ is even, then $\nu_2(2U_{2m})\ge m+1$, while $\nu_2(U_{2m-1})=m-1$ by Lemma~\ref{lm:powers2u}. Hence $\nu_2(b_k)=m-1=\lfloor k/2\rfloor-1$.
If $k=2m+1$ is odd, then $\nu_2(2U_{2m+1})=m+1$. If $m$ is odd, then $\nu_2(U_{2m})=m$ by Lemma~\ref{lm:powers2u}, so $\nu_2(b_k)=m$. If $m$ is even, then either $m=0$ and $U_0=0$, or $m\ge 2$ and $\nu_2(U_{2m})=m+\nu_2(m)+3\ge m+4$; in both cases $\nu_2(b_k)=m+1$. Summarizing,
$$
\nu_2(b_k)=\begin{cases}\lfloor k/2\rfloor-1 & \text{if } k\equiv 0,2\pmod 4,\\
\lfloor k/2\rfloor+1 & \text{if } k\equiv 1\pmod 4,\\
\lfloor k/2\rfloor & \text{if } k\equiv 3\pmod 4.\end{cases}
$$

\smallskip
\noindent\emph{The branch $d_k$, $k\ge 0$.}
If $k=2m+1$ is odd, then $\nu_2(U_{2m+1})=m$ and $\nu_2(U_{2m+2})\ge m+1$, so $\nu_2(d_k)=m=\lfloor k/2\rfloor$.
If $k=2m$ is even, then $d_k=U_{2m}+U_{2m+1}=2^m(X_m+4Y_m)$. For $m$ even, $X_m$ is odd, so $\nu_2(d_k)=m$. For $m$ odd, (\ref{eq:XYmod8}) gives $X_m+4Y_m\equiv 4\pmod 8$, so $\nu_2(d_k)=m+2$. Summarizing,
$$
\nu_2(d_k)=\begin{cases}\lfloor k/2\rfloor+2 & \text{if } k\equiv 2\pmod 4,\\
\lfloor k/2\rfloor & \text{otherwise}.\end{cases}
$$

\smallskip
\noindent\emph{Conclusion.} Since $\nu_2(c_k)=\nu_2(b_k)+1$, it remains to translate the residue of $k$ modulo $4$ into the residue of $n$ modulo $12$:
\begin{center}
\renewcommand{\arraystretch}{1.2}
\begin{tabular}{c|cccc}
 & $k\equiv 0$ & $k\equiv 1$ & $k\equiv 2$ & $k\equiv 3 \pmod 4$\\ \hline
$n=3k$ & $n\equiv 0$:\ $-1$ & $n\equiv 3$:\ $+1$ & $n\equiv 6$:\ $-1$ & $n\equiv 9$:\ $0$\\
$n=3k+1$ & $n\equiv 1$:\ $0$ & $n\equiv 4$:\ $+2$ & $n\equiv 7$:\ $0$ & $n\equiv 10$:\ $+1$\\
$n=3k+2$ & $n\equiv 2$:\ $0$ & $n\equiv 5$:\ $0$ & $n\equiv 8$:\ $+2$ & $n\equiv 11$:\ $0$
\end{tabular}
\end{center}
Here each entry gives $n\pmod{12}$ and the value of $\nu_2(a_n)-\lfloor n/6\rfloor$. This is exactly (\ref{eq:powers2a}).
\end{proof}

\section{Remarks and open questions}\label{s:remarks}

\begin{enumerate}
\item The computation of the exact density of the unranked numbers for $\{a_n\}$ remains an unsolved problem. Empirical evidence shows that it is approximately 25.5\%.
\item In the Introduction, we mentioned that the sequence obtained by the 
combination of the $3$ period patterns of the Fibonacci and tribonacci rules with initial values $a_1=1$, $a_2=1$. The pattern studied in the article, i.e. FTT, is the shortest one that does not degenerate.
Indeed, consider the rule sequence $(r_3,r_4,\ldots)$, with $r_n=F$ or $T$ (F for Fibonacci and T for tribonacci),
where $r_n$ is the rule used to compute $a_n$ from $a_1=a_2=1$.
The sequence studied in this article has $r_n=F$ exactly when $3$ divides $n$, i.e. the pattern $(r_3,r_4,r_5)=FTT$.
The periodic patterns of period at most $3$ starting with $F$ are $F$ (Fibonacci), $FT$, $FFT$, $FTF$, and $FTT$.
The pattern $FT$ gives $a_{n+2}=3a_n$, for $n\geq 3$.
The pattern $FTF$ gives  $a_{3m}=a_{3m-1}+a_{3m-2}$, $a_{3m+1}=2a_{3m}$, $a_{3m+2}=3a_{3m}$, and $a_{3m+3}=5a_{3m}$; thus $a_{n+3} =5a_n$ for $n\geq 3$ and the sequence is eventually geometric.
For $FFT$ is also eventually geometric since $a_{n+3}=5a_n$ for $n\geq 4$.
Therefore $FTT$ is the shortest pattern that is neither Fibonacci nor eventually geometric.

\item Which other patterns of Fibonacci and tribonacci rules of longer period, admit a similar description?

\end{enumerate}

\section{Conclusions}\label{s:conclusions} 
In this article we studied the hybrid Fibonacci-tribonacci, 
$\{a_n\}_{n\geq 1}$ sequence obtained the rule~(\ref{eqn:theone}), 
and initial values $a_1=a_2=1$.
It has three branches: $\{b_n\}$, $\{c_n\}$ and $\{d_n\}$, each satisfying the recurrence relation of second order: $x_n=6x_{n-1}-2x_{n-2}$, which gives Binet type formulae and a rational generating function and allow  the sequence to be extended to all integers.

Our main interest was the set of primes that divide the terms of 
$\{a_n\}$.
Recall that a prime $p$ is ranked if it divides at least one term of the sequence, in which case its rank of apparition is the smallest index $k$ with $p$ divides $a_k$; 
otherwise $p$ is unranked.
Every prime is ranked for the Fibonacci sequence, but this is not true for $\{a_n\}$.
Our results can be summarized as follows.
\begin{itemize}
\item \emph{Characterization.} A prime $p\neq 2,3,7$ is ranked if and only if the point $7/2$ lies on the
orbit of $0$ under the M\"obius map $f(\rho)=1/(6-2\rho)$ of $\PP^1(\FF_p)$
(Lemma~\ref{lemma:orbit-0}). After a linearizing change of coordinates this is equivalent to $\mu\in\langle\theta\rangle$,
where $\theta=8+3\sqrt7$ and $\mu=\frac{4-\sqrt7}{4+\sqrt7}$ in the cyclic group $G$ of order $p-\left(\frac7p\right)$;
in that case the rank of apparition of $p$ in the branch $\{d_n\}$ is the discrete logarithm of $\mu$ to base $\theta$ (Theorem~\ref{thm:dictionary}).
The same dynamics explains the primes dividing the terms with negative indices (Corollary~\ref{coro:negative-n}):
they are exactly the ranked primes.
\item \emph{Infinitely many unranked primes.} 
The set of unranked primes is infinite, and it contains a set of density $1/32$
(Theorem~\ref{thm:main}). The proof combines a $2$-adic obstruction in the group $G$ with the Chebotarev density theorem.
\item \emph{Arithmetic of the powers of $2$.} We determined the exact power of $2$ dividing each term $a_n$
(Theorem~\ref{lm:powers2a}).
\end{itemize}

%The exact density of $\mathcal U$ remains open; some questions in this direction are listed in Section~7.

\medskip
\noindent
{\bf In memory of Florian Luca.}
This paper is dedicated to the memory of Florian Luca. He loved counting primes, and the primes that divide the terms of a linear recurrence, together with the rank of apparition, run through much of his work (see, for example, \cite{ALPS,LT}). We would have liked to show him the density $1/32$ of Theorem~\ref{thm:main}, and to hear what he thought about the exact density of $\mathcal U$, which remains open.

%%%%%%%%%%%%%%%%%%%%%%%%%%%%%%%%%%%%%%%
%
%\medskip

%\noindent
%{\bf Funding:}

\medskip

\noindent
{\bf Conflicts of interest:}
The authors declare to have no conflicts of interests.

\medskip

\noindent
{\bf Data availability statement:}
This article has no associated data generated and/or analyzed.

\medskip

\noindent
{\bf
Author contribution statement:}
Both authors have contributed approximately in one half to the article.
Both authors reviewed and approved the final version of the manuscript.

\begin{center} {\sc Use of Artificial Intelligence}
\end{center}
The  authors used Claude (Anthropic [Sonnet 5.5]) to assist in developing and  checking the proof of Theorem~\ref{thm:main} and to improve the language of the manuscript.
Table~\ref{tab:S} was obtained with the help of Claude.
The authors are responsible for all the mathematical content.

%%%%%%%%%%%%%%%%%%%%%%%%%%%%%%%%%%%%%%%


\begin{thebibliography}{99}

\bibitem{ALPS}{\sc
J. J. Alba Gonz\'alez, F. Luca, C. Pomerance and I. E. Shparlinski,}
On numbers $n$ dividing the $n$th term of a linear recurrence,
\emph{Proc. Edinb. Math. Soc. (2)} \textbf{55} (2012), no.~2, 271--289.

%\bibitem{GAndrews}{\sc  G. Andrews,} Number Theory, \emph{ W. B. Saunders Company}, 1971

%\%bibitem{BQS}{\sc  A. Benjamin, J. Quinn, F. Su,} Phased Tilings and Generalized Fibonacci Identities, \emph{Fibonacci %Quarterly}, \textbf{38}, 282-288, 2000

% \bibitem{BR}{\sc V. Berth\'{e} and M. Rigo}, 
%\emph{Combinatorics, Automata and Number Theory},
%Encyclopedia of Mathematics and its Applications 135. Cambridge, 
%Cambridge University Press, 2010.

%\bibitem{CFHM}{\sc M. Catral, P. Ford, P. Harris, S. Miller, J. Steven J, D. Nelson,}
%Generalizing Zeckendorf?s theorem: the Kentucky sequence.
%\emph{Fibonacci Q.} \textbf{52}, No. 5, 68--90 (2014).

%\bibitem{conceicao}{\sc J.C.D. Concei\c{c}\~{a}o}, 
%Explicit Prime Densities for Lucas Sequence Rank Divisibility. 
%Preprint, arXiv:2604.20014 

%\bibitem{DD}{\sc G.P. Dresden and Z.A. Du},
%A simplified Binet formula for k-generalized Fibonacci numbers. 
%\emph{J. Integer Sequences} \textbf{17} (2014), Article 14.4.7.

%\bibitem{DT}{\sc J.M. Dumont, A. Thomas},
%Syst\`emes de num\'eration et fonctions fractales relatifs aux substitutions.
%\emph{Theor. Comput. Sci.} \textbf{65}, No. 2, 153-169 (1989).

%\bibitem{ELY}{\sc M. Edson, S. Lewis,O. Yayenie},
%The $k$-periodic Fibonacci sequence and an extended Binet's formula. 
%\emph{Integers} \textbf{11}, No. 6, 739-751, A32 (2011).

\bibitem{EPSW}{\sc
G. Everest, A. van der Poorten, I. Shparlinski and T. Ward},
\emph{ Recurrence sequences}. Mathematical Surveys and Monographs, vol. 104. American Mathematical Society (AMS) (2003).

%\bibitem{Galian}{\sc M. J. Galian}, Contemporary Abstract Algebra, Xth Edition,  \emph{CRC Press, Chapman $\&$  Hall Book}, (2020)
%\comment{We can send to Contemporary Abstract Algebra, by Joseph Galian, Xth Edition,  for most of the number theory  basic facts. For more sofisticated stuff we can send them to the thesis of that girl.} 

\bibitem{GS} {\sc E. G\"uday, M. \c{S}ahin},
Linear recurrence relations satisfied by the general conditional sequences.
\emph{Integers} \textbf{26}, Paper No. A5, 19p. (2026).

%\bibitem{GTNP}{\sc P. J. Grabner, R. F. Tichy, I. Nemes, and A. Peth\"o,}
 %Generalized Zeckendorf expansions,
 %\emph{Appl. Math. Lett.} \textbf{7} (1994), no. 2, 25--28.
 
 \bibitem{hardy-wright}{\sc G.H. Hardy, E.M. Wright},
\emph{ An Introduction to the Theory of Numbers}, 4th
edn., Oxford University Press, Oxford, 1960.

%\bibitem{rosen}{\sc  K. Ireland and  M. Rosen}, A Classical Introduction to Modern Number Theory, 2nd ed., \emph{Graduate Texts in Mathematics}\textbf{ 84}, Springer-Verlag, (1990)

%\bibitem{KS}{\sc J. Klaska and L. Skula}, 
%Periods of the tribonacci sequence modulo a prime $p\equiv 1 \pmod 3$, \emph{Fibonacci Quart.} \textbf{48} (2010), 228--235.

 \bibitem{Koshy}{\sc T. Koshy,} 
\emph{  Fibonacci and Lucas Numbers with Applications,} (2018), Wiley.

\bibitem{lagarias1}{\sc J.C. Lagarias}
The set of primes dividing the Lucas numbers has density $2/3$,
\emph{Pacific J. Math.} \textbf{118} (1985), 449--461.

\bibitem{lagarias2}{\sc J.C. Lagarias}
Errata to: The set of primes dividing the Lucas numbers has density $2/3$,
\emph{Pacific J. Math.} \textbf{162} (1994), 393--396.

\bibitem{lang}{\sc S. Lang},
\emph{Algebraic Number Theory}, 2nd edition, Springer, GTM 110, (1994).

%\bibitem{LFKS}{\sc J. Lelis, G. Freitas, A. Kreutz, E. Silva,}
%On the sequences of $(q,k)$-generalized Fibonacci numbers. 
%\emph{Math. Bohem.} \textbf{150}, No. 3, 445--458 (2025).

%\bibitem{LM}{\sc D. Lind, B. Marcus,}  
%\emph{An introduction to symbolic dynamics and coding}, Cambridge:
%Cambridge University Press; 1995.

\bibitem{LT}{\sc F. Luca and E. Tron},
The distribution of self-Fibonacci divisors,
in \emph{Advances in the Theory of Numbers} (A. Alaca et al., eds.), Fields Institute Communications \textbf{77}, Springer, New York, 2015, 149--158.

\bibitem{lucas}{\sc E. Lucas},
Th\'eorie des fonctions num\'eriques simplement p\'eriodiques.
\emph{Amer. J. Math.} \textbf{1} (1878), 184--240, 289--321.
% \textbf{1}, No. 2, 184--196 (1878); 1, No. 3, 197--240 (1878); 1, No. 4, 289--321 (1878). 

%\bibitem{miles}{\sc E.P. Miles},
%Generalized Fibonacci Numbers and Associated
%Matrices.  \emph{Amer, Math. Month.} \textbf{67} (1960), pp 745--752.


\bibitem{Moree&Steven2001}
{\sc P. Moree and P. Stevenhagen,}  Prime divisors of the Lagarias sequence, \emph{J. Théor. Nombres Bordeaux}, \textbf{ 13}  (2001), pp 241–251


%\bibitem{MStwo} {\sc P. Moree and P. Stevenhagen,} A two variable Artin conjecture,
%       J. Number Theory 85 (2000), 291--304  

\bibitem{OEIS}
 The On-Line Encyclopedia of Integer Sequences (OEIS). Published electronically at {\tt https://oeis.org}

%\bibitem{queffelec}{\sc   M.~Queff\'elec},
%  \emph{Substitution Dynamical Systems - Spectral Analysis}. Lecture Notes in Mathematics, Volume 1294.  Springer, %2010.
  
%\bibitem{sanna}{\sc C. Sanna}.
%On the divisibility of the rank of appearance of a Lucas sequence.
%\emph{Int. J. Number Theory} \textbf{18}, No. 10, 2145--2156 (2022).


%\bibitem{somer1979}{\sc  L. Somer}, Which Second‑Order Linear Integral Recurrences Have Almost All Primes as Divisors?, \emph{The Fibonacci Quarterly}  \textbf{17}, No. 2, 111-116, (April 1979)

%  \bibitem{surer}{\sc P. Surer},
%Substitutive number systems. 
%\emph{Int. J. Number Theory} \textbf{16}, No. 8, 1709-1751 (2020).

%\bibitem{trojovsky}{\sc P. Trojovsk\'y},
%Some problems related to the growth of $z(n)$,
%\emph{Adv. Difference Equ.} 2020, Paper No. 270, 9 p. (2020).

%\bibitem{zeck}{\sc E. Zeckendorf,}
%Repr\'esentation des nombres naturels par une somme de nombres de Fibonacci ou de nombres de Lucas. 
%\emph{Bull. Soc. R. Sci. Li\`ege} \textbf{41}, 179-182 (1972).

\end{thebibliography}
\end{document}